\documentclass[12pt,a4paper]{article}

\usepackage{amsmath,amssymb,amsthm}
\usepackage{geometry}
\usepackage{hyperref}

\newtheorem{theorem}{Theorem}[section]

\newtheorem{proposition}[theorem]{Proposition}
\newtheorem{corollary}[theorem]{Corollary}

\theoremstyle{definition}

\newtheorem{example}[theorem]{Example}

\theoremstyle{remark}

\newcommand{\R}{\mathbb R}
\newcommand{\C}{\mathbb C}

\newcommand{\CC}{\mathcal C}
\newcommand{\MC}{\mathcal M_c}
\newcommand{\Ann}{\operatorname{Ann}}
\newcommand{\spn}{\operatorname{span}}
\newcommand{\supp}{\operatorname{supp}}
\newcommand{\Exp}{\operatorname{Exp}}

\title{Spectral Measures and Character Spectral
Synthesis on Locally Compact Abelian Groups}

\author{L\'aszl\'o Sz\'ekelyhidi\\[2pt]
\small Institute of Mathematics, University of Debrecen, Debrecen, Hungary\\
\small\texttt{szekely@science.unideb.hu}}
\date{}

\begin{document}

\maketitle

\begin{abstract}
We investigate the connection between spectral measures
and spectral sets in the sense of Fuglede and character spectral synthesis in
translation-invariant spaces of continuous functions
on locally compact Abelian groups.
We show that a variety on a locally compact Abelian
group is generated by a system of characters
orthogonal with respect to a compactly supported
positive measure if and only if the corresponding
$L^2$-seminorm is translation invariant on the
variety.
Under these conditions, character spectral synthesis
holds in the variety, and the lattice of
subvarieties is isomorphic to the power set of
the character spectrum. The corresponding weak$^*$-closed ideals of the measure algebra are completely
determined by their zero sets, without involving
higher-order derivations.
As an application, we characterize compactly
supported spectral measures, and hence relatively
compact spectral sets, in terms of varieties on
the underlying group and their restriction operators.
\end{abstract}


\medskip


\section{Introduction}

Spectral synthesis and Fuglede spectrality are both
concerned with the topological generation of
function spaces by distinguished elementary
functions. However, the underlying function spaces,
their topologies, and the nature of the generating
systems are different.
\vskip.2cm
Let $G$ be a locally compact Abelian group, and let $\CC(G)$ denote the space of
all continuous complex-valued functions on $G$,
equipped with the topology of uniform convergence
on compact sets.
For every $t\in G$, the translation operator
$\tau_t$ is defined by
\[
 \tau_t f(x)=f(x+t)
 \qquad(x\in G).
\]

A closed translation-invariant linear subspace
of $\CC(G)$ is called a {\it variety}.
An exponential on $G$ is a continuous homomorphism
from $G$ into the multiplicative group
$\C^\times$ of all nonzero complex numbers. The set of all exponentials on $G$
is denoted by $\Exp(G)$.
An exponential $m$ is called a \hbox{{\it character} if}
\[
 |m(x)|=1
 \qquad(x\in G).
\]
The characters constitute the Pontryagin dual
$\widehat G$ of $G$.

A variety is called {\it synthesizable} if its
finite-dimensional subvarieties span a dense
subspace. Equivalently, it is generated by the
exponential monomials belonging to it.
A variety $V$ in $\CC(G)$ is called
\emph{character synthesizable} if the linear span of all characters in $V$ is dense in $V$.
We say that \emph{character spectral synthesis holds in} a variety
$V$ if every subvariety of $V$ is character
synthesizable. \emph{Character spectral synthesis holds on}
$G$ means that it holds in $\CC(G)$.
\vskip.2cm
Character synthesizability of an individual variety also occurs
in the literature under the name of strict
spectral synthesis; see, for instance,
\cite{Platonov2015}.
Clearly, character synthesizability implies
synthesizability, but the converse does not
hold in general.
For example, the variety
$
 V=\spn\{1,x\}
$
on $\R$ is synthesizable but not character
synthesizable.
\vskip.2cm
Let $\rho$ be a probability
Radon measure on $G$.
The measure $\rho$ is called \emph{spectral} if
there exists a set $\Lambda$ of characters
which forms an orthonormal basis in $L^2(\rho)$.
In this case, $\Lambda$ is called a {\it spectrum}
of $\rho$, and $(\rho,\Lambda)$ is called a
{\it spectral pair}.
\vskip.2cm
The classical notion of a {\it spectral set}, introduced
by Fuglede \cite{Fuglede1974}, is a special case
of this definition.
Indeed, if $\Omega\subseteq G$ is a Haar-measurable
set of finite positive Haar measure, then $\Omega$
is spectral if and only if the probability measure
\[
 d\rho(x)=\frac{1}{\sigma(\Omega)}
 \mathbf 1_\Omega(x)\,d\sigma(x)
\]
is spectral, where $\sigma$ denotes a Haar measure on $G$.
The formulation of spectral pairs in the setting
of locally compact Abelian groups can be found
in \cite{JorgensenPedersen1999}.
\vskip.2cm
Thus the three notions under consideration are
the following:

\begin{itemize}
 \item Spectral synthesis: topological generation
 of a variety by the exponential monomials
 belonging to the variety.

 \item Character synthesizability: topological generation
 of a variety by the characters belonging to
 the variety.

 \item Fuglede spectrality: topological generation
 of $L^2(\Omega)$ by a mutually orthogonal family
 of characters restricted to $\Omega$.
\end{itemize}

In the first two cases, topological generation
refers to uniform convergence on compact subsets
of the underlying group $G$, and the functions
are defined on the whole group.
In the third case, topological generation refers
to convergence in the $L^2$-norm, and the functions
are defined on the set $\Omega$, up to sets of
measure zero.
The connection between the two settings is
provided by the restriction operator.
\vskip.2cm
Fuglede's conjecture concerns the equivalence between spectrality
and translational tiling. Corollary~\ref{cor:spectralsets}
reformulates the spectrality side for relatively compact
Haar-measur\-able sets of positive measure: $\Omega$ is spectral
exactly when there is a variety whose restriction to $\Omega$
is dense in $L^2(\Omega)$ and on which the induced $L^2$-seminorm
is translation invariant. Character spectral synthesis then holds
in that variety. This reformulation gives a variety-theoretic
condition to compare with translational tiling.
\vskip.2cm
Throughout this paper, $G$ denotes an arbitrary
locally compact Abelian group, and $\sigma$ denotes
a fixed Haar measure on $G$.

\section{Restriction and translation-invariant norms}\label{sec:restriction}

Let $\rho$ be a compactly supported probability
Radon measure on $G$, and put
$
 S=\supp\rho.
$
We define the canonical restriction operator
\[
 R_\rho:\CC(G)\longrightarrow L^2(\rho)
\]
by assigning to every $f\in\CC(G)$ its
$\rho$-equivalence class.
Clearly, $R_\rho$ is continuous, since
\[
 \|R_\rho f\|_{L^2(\rho)}
 \leq \sup_{x\in S}|f(x)|.
\]

Conventionally we write
\[
 \|f\|_\rho=
 \left(\int_G|f(x)|^2\,d\rho(x)\right)^{1/2}
 \qquad(f\in\CC(G)).
\]
In general, this is a seminorm on $\CC(G)$. Now assume that $V$ is a variety in $\CC(G)$, such that this seminorm is translation invariant on $V$, i.e.

\[
 \|\tau_t f\|_\rho=\|f\|_\rho
 \]
holds for each $f\in V$ and $t\in G$.
Then, for every compact subset $K$ of $G$, we have
\begin{equation}\label{eq:localestimate}
 \int_K|f(x)|^2\,d\sigma(x)
 \leq \sigma(K-S)\|f\|_\rho^2
 \qquad(f\in V).
\end{equation}

\noindent Indeed, we put $D=K-S$, then $D$ is compact, and
$
 K\subseteq D+y$
for each $y\in S$.
Hence, by the translation invariance of the seminorm and Fubini's theorem, we obtain
$$\sigma(D)\|f\|_\rho^2
=
 \int_D\int_S|f(t+y)|^2\,d\rho(y)\,d\sigma(t)
 =
 \int_S\int_{D+y}|f(x)|^2\,d\sigma(x)\,d\rho(y).
 $$
Since $K\subseteq D+y$ for each $y\in S$, this is at least
$$
 \int_S\int_K|f(x)|^2\,d\sigma(x)\,d\rho(y)
 =
 \int_K|f(x)|^2\,d\sigma(x).
 $$

\noindent In particular, under the above assumptions, the restriction operator
$
 R_\rho:V\longrightarrow L^2(\rho)
$
is injective. Indeed, if $\|f\|_\rho=0$, then
\eqref{eq:localestimate} gives $\int_K |f|^2\,d\sigma=0$
for every compact $K$. Continuity of $f$ and full support of
$\sigma$ give $f=0$. Consequently, under the above assumptions,

\[
 \langle f,g\rangle_\rho
 =
 \int_G f(x)\overline{g(x)}\,d\rho(x)
\]
defines an inner product on $V$.
By the polarization identity, this inner
product is translation invariant:
\begin{equation}\label{eq:invariantinner}
 \langle\tau_t f,\tau_t g\rangle_\rho
 =
 \langle f,g\rangle_\rho
 \qquad(f,g\in V,\ t\in G).
\end{equation}

\begin{proposition}\label{prop:exponentials}
If the above seminorm is translation invariant on the variety $V$, then
every exponential
belonging to $V$ is a character.
Moreover, distinct characters belonging to
$V$ are orthogonal with respect to $\rho$.
\end{proposition}

\begin{proof}
Let $m$ be an exponential in $V$.
Since
$
 \tau_t m=m(t)m
 $
for $t$ in $G$,
translation invariance of the norm yields
\[
 \|m\|_\rho=|m(t)|\|m\|_\rho.
\]

\noindent As $\|m\|_\rho>0$, we obtain
$
 |m(t)|=1$
 for each $t$ in $G$
 consequently, $m$ is a character.
\vskip.2cm
Now let $m\neq n$ be two characters in $V$.
By \eqref{eq:invariantinner},
\[
 \langle m,n\rangle_\rho
 =
 m(t)\overline{n(t)}
 \langle m,n\rangle_\rho
 \qquad(t\in G).
\]

Since $m$ and $n$ are distinct characters,
there exists $t\in G$ such that
$
 m(t)\overline{n(t)}\neq1,
$
hence
$
 \langle m,n\rangle_\rho=0,
$
which completes the proof.
\end{proof}

\section{Varieties generated by orthogonal systems
\texorpdfstring{\\}{ }of characters}

For every set of characters $\Lambda$ on $G$ we denote by $V_{\Lambda}$ the closure of the linear span of $\Lambda$ in $\mathcal C(G)$. Clearly, $V_{\Lambda}$ is a
character synthesizable variety.
Suppose that the elements of $\Lambda$ form
an orthonormal system in $L^2(\rho)$, that is,
\begin{equation}\label{eq:orthogonality}
 \int_G m(x)\overline{n(x)}\,d\rho(x)
 =\delta_{m,n}
 \qquad(m,n\in\Lambda).
\end{equation}

\begin{proposition}\label{prop:invariance}
For every $f\in V_\Lambda$ and $t\in G$,
\[
 \|\tau_t f\|_\rho=\|f\|_\rho.
\]
\end{proposition}

\begin{proof}
Suppose first that
\[
 f=\sum_{m\in F}c_m m,
\]
where $F$ is a finite subset of $\Lambda$.
By orthogonality,
\[
 \|f\|_\rho^2=\sum_{m\in F}|c_m|^2.
\]
On the other hand,
\[
 \tau_t f=\sum_{m\in F}c_m m(t)m.
\]
Since the elements of $\Lambda$ are characters,
\[
 \|\tau_t f\|_\rho^2
 =
 \sum_{m\in F}|c_m m(t)|^2
 =
 \sum_{m\in F}|c_m|^2.
\]
Thus the assertion holds for every finite
linear combination of elements of $\Lambda$.
By continuity, it extends to $V_\Lambda$.
\end{proof}

\begin{theorem}\label{thm:exactspectrum}
The exponentials belonging to $V_\Lambda$
are precisely the elements of $\Lambda$.
\end{theorem}

\begin{proof}
Clearly, $\Lambda\subseteq V_\Lambda$.
Now let $m$ be an exponential belonging to
$V_\Lambda$, then $m$ is a character, by Proposition \ref{prop:exponentials}.
Suppose that $m$ is not in $\Lambda$.
Again, by Proposition \ref{prop:exponentials},
\[
 \langle m,n\rangle_\rho=0
 \qquad(n\in\Lambda).
\]
However, the continuity of the restriction
operator implies that
$
 R_\rho m$ is in the closure of the linear span of 
$R_\rho(\Lambda)$.
Consequently, $R_\rho m$ is orthogonal to
itself, and hence
$
 \|m\|_\rho=0.
$
This contradicts the equality $\|m\|_\rho=1$,
therefore $m\in\Lambda$.
\end{proof}

\begin{corollary}\label{cor:discreteness}
The set $\Lambda$ is uniformly discrete in
$\widehat G$.
\end{corollary}

\begin{proof}
For every $m\in\widehat G$, put
\[
 \widehat\rho(m)
 =
 \int_G\overline{m(x)}\,d\rho(x).
\]
By orthogonality,
$
 \widehat\rho(mn^{-1})=0$
for $m,n\in\Lambda$, $m\neq n$.
Since $\widehat\rho$ is continuous and
$\widehat\rho(1)=1$, there exists a neighbourhood
$U$ of the identity in $\widehat G$ such that
$\widehat\rho$ does not vanish on $U$.
Consequently,
\[
 (\Lambda\Lambda^{-1})\cap U
 \subseteq\{1\},
\]
which proves uniform discreteness.
\end{proof}

\section{A criterion for character spectral synthesis}

\begin{theorem}\label{thm:maincriterion}
Let $V$ be a variety in $\CC(G)$, and let
$\rho$ be a compactly supported probability
Radon measure on $G$.
Then the following statements are equivalent.
\begin{enumerate}
 \item[(i)] The seminorm $\|\cdot\|_\rho$
 is translation invariant on $V$.

 \item[(ii)] The variety $V$ is character
 synthesizable, and distinct characters
 belonging to $V$ are orthogonal in $L^2(\rho)$.
\end{enumerate}
If either of these conditions holds, then
character spectral synthesis holds in $V$.
\end{theorem}

\begin{proof}
The implication $(ii)\Rightarrow(i)$ is clear.
We prove the converse.
Suppose that $\|\cdot\|_\rho$ is translation
invariant on $V$, then 
$\|\cdot\|_\rho$ is a norm on $V$.
\vskip.2cm
Let $\mathcal H$ denote the Hilbert space
completion of $V$ with respect to this norm,
and let
$
 j:V\longrightarrow\mathcal H
$
denote the canonical embedding.
The translation operators on $V$ extend to
unitary operators $U_t$ on $\mathcal H$.
Since translations are continuous in the
compact-open topology, and $j(V)$ is dense
in $\mathcal H$, the mapping
$
 t\longmapsto U_t
$
is a strongly continuous unitary
representation of $G$ on $\mathcal H$.
For $\varphi\in C_c(G)$, define
\[
 Q_\varphi f=\varphi*f,
\]
where
\[
 (\varphi*f)(x)
 =
 \int_G\varphi(y)f(x-y)\,d\sigma(y).
\]
Since $V$ is a variety, $Q_\varphi$ maps
$V$ into itself.
We first show that $Q_\varphi$ extends
continuously from $\mathcal H$ into $V$,
where $V$ is equipped with the compact-open
topology.
Let $K$ be a compact subset of $G$ and put
$
 L=K-\supp\varphi.
$
By the Cauchy--Schwarz inequality and 
\eqref{eq:localestimate}, 
\[
 \sup_{x\in K}|(\varphi*f)(x)|
 \leq
 \|\varphi\|_{L^2(\sigma)}
 \left(\int_L|f(x)|^2\,d\sigma(x)\right)^{1/2}\\
 \leq
 \|\varphi\|_{L^2(\sigma)}
 \sigma(L-S)^{1/2}\|f\|_\rho.
\]
Since $V$ is complete in the compact-open
topology, it follows that there is a unique
continuous extension
\[
 B_\varphi:\mathcal H\longrightarrow V
\]
satisfying
\[
 B_\varphi j(f)=\varphi*f
 \qquad(f\in V).
\]
Define
$
 A_\varphi=jB_\varphi,
$
then $A_\varphi$ is a bounded operator
on $\mathcal H$.
In fact, by translation invariance of the
norm,
\[
 \|A_\varphi\|
 \leq\|\varphi\|_{L^1(\sigma)}.
\]
We claim that $A_\varphi$ is a compact operator.
To see this, consider the set
\[
 \mathcal F_\varphi=
 \{B_\varphi u|_S:
       u\in\mathcal H,\ \|u\|_{\mathcal H}\leq1\}.
\]
The preceding estimate shows that this
family is uniformly bounded in $C(S)$.
We prove that it is also equicontinuous.
\vskip.2cm
Choose a compact symmetric neighbourhood
$N$ of zero in $G$, and put
$
 L_0=\supp\varphi+N.
$
For each $t\in N$ and $f\in V$, we have
\[
 (\varphi*f)(x+t)-(\varphi*f)(x)=
 \int_G
 \big(\varphi(y+t)-\varphi(y)\big)
 f(x-y)\,d\sigma(y).
\]

The function $\tau_t\varphi-\varphi$ is
supported in $L_0$. Consequently, for $x\in S$,
\[
 |(\varphi*f)(x+t)-(\varphi*f)(x)|
\leq
 \|\tau_t\varphi-\varphi\|_{L^2(\sigma)}
 \left(\int_{S-L_0}|f(y)|^2\,d\sigma(y)\right)^{1/2}\\
\leq
 C\|\tau_t\varphi-\varphi\|_{L^2(\sigma)}
 \|f\|_\rho,
\]
where
\[
 C=\sigma(S-L_0-S)^{1/2}.
\]
This estimate extends by continuity to
the operators $B_\varphi$ on $\mathcal H$.
Since
$
 \|\tau_t\varphi-\varphi\|_{L^2(\sigma)}
 \longrightarrow0
$ as $t\longrightarrow 0$,
the family $\mathcal F_\varphi$ is
equicontinuous, and 
by the Arzel\`a--Ascoli theorem,
$\mathcal F_\varphi$ is relatively compact
in $C(S)$.
As the norm of $j(f)$ in $\mathcal H$
is precisely the $L^2(\rho)$-norm of $f|_S$,
we conclude that $A_\varphi$ is compact.
Now put
\[
 \widetilde\varphi(x)=\overline{\varphi(-x)}.
\]

Translation invariance of the inner
product implies that
$
 A_\varphi^*=A_{\widetilde\varphi}.
$
Moreover, since $G$ is Abelian,
\[
 A_\varphi A_\psi
 =
 A_\psi A_\varphi
 \qquad(\varphi,\psi\in C_c(G)).
\]
Thus each $A_\varphi$ is a compact
normal operator.
In addition, $A_\varphi$ commutes with
every $U_t$.
\vskip.2cm

 Let $E$ be an eigenspace of $A_\varphi$
corresponding to a nonzero eigenvalue
$\alpha$.
Then $E$ is finite-dimensional and
invariant under all the operators $U_t$.
The restrictions of the operators $U_t$
to $E$ form a commuting family of unitary
operators. Hence $E$ has an orthonormal
basis consisting of common eigenvectors.
Let $u$ be one of these eigenvectors.
There is a continuous character $m$
on $G$ such that
\[
 U_tu=m(t)u
 \qquad(t\in G).
\]
Since
$
 A_\varphi u=\alpha u,
$
we have
$
 u=\alpha^{-1}jB_\varphi u.
$
In particular, $u=j(f)$ for some $f\in V$.
By the injectivity of $j$ we have
\[
 \tau_t f=m(t)f
 \qquad(t\in G).
\]
Evaluating at zero, we obtain
$
 f(t)=f(0)m(t)
$ for $t\in G$.
Since $f$ is nonzero, $f(0)\neq0$. Consequently, $m\in V$.
\vskip.2cm
We have thus shown that every nonzero
eigenspace of every operator $A_\varphi$
is spanned by images under $j$ of
characters belonging to $V$.
Put
$
 \Lambda=V\cap\widehat G,
 $
then, by the spectral theorem for compact
normal operators,
\[
 \overline{\operatorname{ran}A_\varphi}
 \subseteq
 \overline{\spn j(\Lambda)}^{\,\mathcal H}
 \qquad(\varphi\in C_c(G)).
\]

Let $(\varphi_\beta)$ be a nonnegative
compactly supported continuous approximate
identity, normalized by
\[
 \int_G\varphi_\beta(x)\,d\sigma(x)=1,
\]
then we have
\[
 A_{\varphi_\beta}u\longrightarrow u
 \qquad(u\in\mathcal H).
\]

Indeed, this follows first for $u\in j(V)$
from compact-open convergence of the
corresponding convolutions, and then for
all $u\in\mathcal H$ by density and the
estimate
$
 \|A_{\varphi_\beta}\|\leq1.
$
Consequently, the $\mathcal H$-closure of the linear span of $j(\Lambda)$ is $\mathcal H$.
\vskip.2cm
It remains to show that $V$ is the compact-open closure of $\spn\Lambda$.
Let $f\in V$, and we choose a net $(s_\gamma)$
of finite linear combinations of elements
of $\Lambda$ such that
$
 \|f-s_\gamma\|_\rho\longrightarrow0.
$
For each $\varphi\in C_c(G)$,
continuity of $B_\varphi$ gives
$
 \varphi*s_\gamma\longrightarrow\varphi*f
$
in the compact-open topology.
Since
$
 \varphi*m=\widehat\varphi(m)m$
 for each $m$ in $\widehat G$,
where
\[
 \widehat\varphi(m)
 =
 \int_G\varphi(x)\overline{m(x)}\,d\sigma(x),
\]
we have that 
$ \varphi*s_\gamma$ is in $\spn\Lambda$.
Consequently, the $\mathcal C(G)$-closure of the linear span of $\Lambda$ includes $\varphi*f$ for each compactly supported continuous $\varphi$ on $G$.
Applying the approximate identity once
more, we obtain
$
 \varphi_\beta*f\longrightarrow f
$
in the compact-open topology.
Therefore, $f$ is in the $\mathcal C(G)$-closure of the linear span of $\Lambda$.
As $f\in V$ was arbitrary, we conclude that the closure of the linear span of the characters in $V$ is $V$, i.e. $V$ is character synthesizable.
The orthogonality of the distinct characters
belonging to $V$ follows from Proposition
\ref{prop:exponentials}.
Finally, every subvariety $W$ of $V$
inherits the translation invariance of
the seminorm $\|\cdot\|_\rho$.
Applying the result just proved to $W$,
we conclude that $W$ is character
synthesizable.
This completes the proof.
\end{proof}

\section{The lattice of subvarieties}

Let $\Lambda\subseteq\widehat G$ be an
orthonormal system in $L^2(\rho)$, where
$\rho$ is a compactly supported probability
Radon measure.

\begin{theorem}\label{thm:characterspectralsynthesis}
Character spectral synthesis holds in $V_\Lambda$.
More precisely, if $W$ is a subvariety
of $V_\Lambda$, then $W=V_{W\cap \Lambda}$.
\end{theorem}

\begin{proof}
By Proposition \ref{prop:invariance},
the norm $\|\cdot\|_\rho$ is translation
invariant on $V_\Lambda$.
Hence, by Theorem \ref{thm:maincriterion},
character spectral synthesis holds in $V_\Lambda$,
so every subvariety $W$ of $V_\Lambda$
is character synthesizable.
By Theorem \ref{thm:exactspectrum} we have 
$
 V_\Lambda\cap\widehat G=\Lambda.
$
Consequently,
$
 W\cap\widehat G=W\cap\Lambda,
$
and therefore
\[
 W=
 \overline{\spn(W\cap\widehat G)}
 =
 V_{W\cap\Lambda}.
\]
\end{proof}

For $m\in\Lambda$, define
$
 P_m f(x)=
 \int_G f(x+y)\overline{m(y)}\,d\rho(y).
$
The operator $P_m$ is continuous on
$\CC(G)$ and leaves every variety
invariant.
By orthogonality, we have
\[
 P_m n=
 \begin{cases}
  m,&n=m,\\
  0,&n\neq m,
 \end{cases}
 \qquad(n\in\Lambda).
\]
Consequently, for every $f\in V_\Lambda$ we have
\begin{equation}\label{eq:projection}
 P_m f=c_m(f)m,
\end{equation}
where
\[
 c_m(f)=\int_G f(y)\overline{m(y)}\,d\rho(y).
\]
Thus $P_m$ is a continuous projection
of $V_\Lambda$ onto $\spn\{m\}$.
\vskip.5cm
\begin{corollary}\label{cor:cyclic}
Let $f\in V_\Lambda$, and let $\tau(f)$ denote
the variety generated by $f$.
Then $\tau(f)$ is the closure of the linear span of those characters in $\Lambda$ satisfying $c_m(f)\ne 0$.
\end{corollary}

\begin{proof}
Let
$
 E=\{m\in\Lambda:c_m(f)\neq0\},
$
then, by \eqref{eq:projection}, we have that $m$ is in $\tau(f)$ for $m$ in $E$.
Conversely, if $m\notin E$, then
$
 P_m f=0.
$
Since $P_m$ commutes with translations
and is continuous, it vanishes on
$\tau(f)$.
As $P_m m=m$, we conclude that
$m\notin \tau(f)$.
Hence
$
 \tau(f)\cap\Lambda=E,
$
and the assertion follows from Theorem
\ref{thm:characterspectralsynthesis}.
\end{proof}

\begin{corollary}\label{cor:lattice}
The mapping
$
 E\longmapsto V_E
$
is an order isomorphism between the family of subsets of $\Lambda$
and
the lattice of subvarieties of
$V_\Lambda$.
In particular, for arbitrary families
$(E_j)_{j\in J}$ of subsets of $\Lambda$,
\[
 \bigcap_{j\in J}V_{E_j}
 =
 V_{\bigcap_{j\in J}E_j},\hskip1cm  \overline{\sum_{j\in J}V_{E_j}}
 =
 V_{\bigcup_{j\in J}E_j}.
\]
\end{corollary}
\noindent (Here the intersection of an empty family is understood to be
$V_\Lambda$, and the closed sum of an empty family is $\{0\}$.)

\begin{proof}
Surjectivity follows from Theorem
\ref{thm:characterspectralsynthesis}.
By Theorem \ref{thm:exactspectrum},
applied to each subset $E\subseteq\Lambda$,
we have
$
 V_E\cap\widehat G=E.
$
Consequently,
\[
 V_E\subseteq V_F
 \quad\Longleftrightarrow\quad
 E\subseteq F.
\]
This proves the order isomorphism, and
the lattice identities follow.
\end{proof}
\vskip.2cm
The subvariety description has a dual formulation. Let $\MC(G)$
be the convolution algebra of compactly supported complex Radon
measures with the weak$^*$-topology induced by $\CC(G)$. Write
$\Ann V=\{\mu\in\MC(G):\mu*f=0\text{ for all }f\in V\}$, and
use $\Ann I$ for the variety annihilated by all measures in an ideal $I$.
Here $(\mu*f)(x)=\int_G f(x-y)\,d\mu(y)$.
\vskip.2cm

For $m$ in $\Exp(G)$, put
$\widehat\mu(m)=\int_G m(-x)\,d\mu(x)$ and
$M_m=\{\mu\in\MC(G):\widehat\mu(m)=0\}$. For a weak$^*$-closed
ideal $I$, let $Z(\widehat I)$ denote the common zero set of these
transforms in $\Exp(G)$.

\begin{corollary}\label{cor:ideals}
Put $I_\Lambda=\Ann V_\Lambda$. Every weak$^*$-closed ideal
$I$ containing $I_\Lambda$ has a unique representation
\[
 I=\bigcap_{m\in E}M_m,\qquad E=Z(\widehat I)\subseteq\Lambda.
\]
The correspondence $E\mapsto\Ann V_E$ reverses inclusion and
identifies the power set of $\Lambda$ with the lattice of these ideals.
\end{corollary}

\begin{proof}
By annihilator duality, $W=\Ann I$ is a subvariety of $V_\Lambda$
and $I=\Ann W$. By Corollary \ref{cor:lattice}, there is a unique
$E\subseteq\Lambda$ with $W=V_E$. The identity
$\mu*m=\widehat\mu(m)m$ gives $I=\bigcap_{m\in E}M_m$ and shows
that $Z(\widehat I)$ consists of the exponentials in $W$.
By Theorem \ref{thm:exactspectrum} applied to $E$, these are
exactly the elements of $E$. The order statement follows from
annihilator duality and Corollary \ref{cor:lattice}.
\end{proof}

Thus only zeroth-order information is required in the terminology
of localization \cite{Szekelyhidi2023,Szekelyhidi2024}.

\section{A characterization of spectral measures}

We now establish the main connection
between spectral measures and character
spectral synthesis.

\begin{theorem}\label{thm:spectralmeasure}
Let $G$ be a locally compact Abelian group,
and let $\rho$ be a compactly supported
probability Radon measure on $G$.
Then the following statements are equivalent.

\begin{enumerate}
 \item[(i)] The measure $\rho$ is spectral.

 \item[(ii)] There exists a character
 synthesizable variety $V$ in $\CC(G)$
 such that
 \begin{enumerate}
  \item[(a)] $R_\rho(V)$ is dense in $L^2(\rho)$;

  \item[(b)] distinct characters belonging
  to $V$ are orthogonal in $L^2(\rho)$.
 \end{enumerate}

 \item[(iii)] There exists a variety $V$
 in $\CC(G)$ such that $R_\rho(V)$ is
 dense in $L^2(\rho)$ and the seminorm
 $\|\cdot\|_\rho$ is translation invariant
 on $V$.
\end{enumerate}

Character spectral synthesis holds in $V$
satisfying the conditions in $(ii)$ or $(iii)$.
\end{theorem}

\begin{proof}
$(i)\Rightarrow(ii)$.
Suppose that $\rho$ is spectral with
spectrum $\Lambda$.
Define $V_{\Lambda}$ as the $\mathcal C(G)$-closure of the linear span of $\Lambda$.
Clearly, $V_\Lambda$ is character
synthesizable.
By completeness of $\Lambda$ in
$L^2(\rho)$ we have
\[
 \overline{R_\rho(V_\Lambda)}^{\,L^2(\rho)}
 =
 L^2(\rho).
\]
By Theorem \ref{thm:exactspectrum},
$
 V_\Lambda\cap\widehat G=\Lambda.
$
Hence distinct characters belonging
to $V_\Lambda$ are orthogonal in
$L^2(\rho)$.
\vskip.2cm
$(ii)\Rightarrow(i)$.
Suppose that $V$ satisfies the conditions
in $(ii)$, and put
$
 \Lambda=V\cap\widehat G.
$
By character synthesizability, we have  that $V$ is the  $\mathcal C(G)$-closure of the linear span of $\Lambda$.
Since $R_\rho$ is continuous,
\[
 \overline{R_\rho(V)}^{\,L^2(\rho)}
 =
 \overline{\spn R_\rho(\Lambda)}^{\,L^2(\rho)}.
\]
Here the left-hand side is $L^2(\rho)$
by assumption,
furthermore, the elements of $\Lambda$
are mutually orthogonal in $L^2(\rho)$.
Since $\rho$ is a probability measure, we have
$
 \|m\|_\rho=1
$
for each $m$ in $\Lambda$.
Consequently, $\Lambda$ is an
orthonormal basis in $L^2(\rho)$,
and $\rho$ is spectral.
\vskip.2cm
Finally, by Theorem \ref{thm:maincriterion},
$(ii)$ and $(iii)$ are equivalent, and character spectral
synthesis holds in every variety satisfying either condition.
\end{proof}

\begin{corollary}\label{cor:correspondence}
For a compactly supported probability
Radon measure $\rho$, there is a
one-to-one correspondence between the
spectra of $\rho$ and the varieties
satisfying condition $(iii)$ of
Theorem \ref{thm:spectralmeasure}.
The correspondence is given by
\[
 \Lambda\longmapsto V_\Lambda,
 \qquad
 V\longmapsto V\cap\widehat G.
\]
\end{corollary}

\begin{proof}
The assertions follow from Theorems
\ref{thm:exactspectrum} and
\ref{thm:spectralmeasure}.
\end{proof}

\begin{corollary}\label{cor:spectralsets}
Let $\Omega\subseteq G$ be a relatively
compact Haar-measurable set of positive
Haar measure.
Then $\Omega$ is spectral if and only
if there exists a variety $V$ in $\CC(G)$ 
such that the image of $V$ under the restriction $R_{\Omega}$ is dense in $L^2(\Omega)$
and
\[
 \int_\Omega|f(x+t)|^2\,d\sigma(x)
 =
 \int_\Omega|f(x)|^2\,d\sigma(x)
\]
holds for every $f\in V$ and $t\in G$.
In this case, $R_\Omega$ is injective
on $V$, and character spectral synthesis
holds in $V$.
\end{corollary}

\begin{proof}
Apply Theorem \ref{thm:spectralmeasure}
to the probability measure
\[
 d\rho=\frac{1}{\sigma(\Omega)}
 \mathbf 1_\Omega\,d\sigma.
\]
The injectivity of $R_\Omega$ on $V$ follows from
\eqref{eq:localestimate}, as in Section~\ref{sec:restriction}.
\end{proof}

\section{Examples}

\begin{example}
Let $G$ be a compact Abelian group, and
let $\rho$ be its normalized Haar measure.
Then the whole dual group $\widehat G$
is an orthonormal basis in $L^2(\rho)$.
Moreover,
\[
 V_{\widehat G}=\CC(G)
\]
by the Stone--Weierstrass theorem.
Consequently, character spectral synthesis holds on $G$,
and each variety in $\CC(G)$ is determined uniquely by
its character spectrum.
In this way, the classical description
of varieties on compact Abelian groups
is recovered as a special case of the
preceding results. For the compact-group case, see
\cite{Szekelyhidi2010}. For the broader class of element-wise compact
Abelian groups, see \cite[Theorem~1.1 and Proposition~1.1]{Platonov2015}.
\end{example}

\begin{example}
Let $G=\R^n$, and let
$
 \Omega=[0,1)^n.
$
The characters
\[
 e_k(x)=\exp(2\pi i\langle k,x\rangle),
 \qquad k\in\mathbb Z^n,
\]
form an orthonormal basis in $L^2(\Omega)$.
The corresponding variety $V_{\Lambda}$, which is the $\mathcal C(\R^n)$-closure of the linear span of the $e_k$'s,
is the space of all continuous functions
on $\R^n$ which are periodic with
respect to the lattice $\mathbb Z^n$.

Character spectral synthesis holds in $V_\Lambda$.
For $n\geq 2$, this gives an example where character
spectral synthesis holds in a particular variety and
spectral synthesis fails on the underlying group $\R^n$.
\end{example}

\begin{example}
	Let $G$ be an LCA group and let $H$
	be a discrete subgroup such that
	$G/H$ is compact.
	Suppose that $\Omega\subseteq G$ is relatively compact and
	Haar-measurable, and that almost every point of $G$ belongs to
	exactly one translate $\Omega+h$, with $h\in H$. In other words, \(\Omega\) tiles \(G\) by translations from \(H\), up to Haar-null sets.
	Put
	\[
	H^\perp=
	\{m\in\widehat G:
	m(t)=1\text{ for every }t\in H\}.
	\]
	Then $\Omega$ is spectral with
	spectrum $H^\perp$.
	The associated variety is
	\[
	V_{H^\perp}=
	\{f\in\CC(G):
	\tau_t f=f\text{ for every }t\in H\},
	\]
	which is canonically identified with
	$\CC(G/H)$.
	\vskip.2cm
	
	The subvariety and ideal-lattice
	descriptions therefore reduce in this
	case to the corresponding descriptions
	on the compact Abelian group $G/H$.
\end{example}

\section*{Acknowledgement}
Supported by the University of Debrecen, Program for Scientific Publication.

\section*{Data Availability Statement}
Data sharing is not applicable to this article as no datasets were generated
or analysed during the current study; the work proceeds within a purely
theoretical framework.

\section*{Conflicts of interest}
None.

\section*{Financial support}
None.


\begin{thebibliography}{99}

\bibitem{Fuglede1974}
B.~Fuglede,
\emph{Commuting self-adjoint partial differential
operators and a group theoretic problem},
J. Funct. Anal. \textbf{16} (1974), 101--121.

\bibitem{JorgensenPedersen1999}
P.~E.~T. Jorgensen and S.~Pedersen,
\emph{Spectral pairs in Cartesian coordinates},
J. Fourier Anal. Appl. \textbf{5} (1999),
285--302.

\bibitem{Platonov2015}
S.~S. Platonov,
\emph{On spectral synthesis on element-wise
compact Abelian groups},
Sb. Math. \textbf{206} (2015), 1150--1172.

\bibitem{Szekelyhidi2010}
L.~Sz\'ekelyhidi,
\emph{Spectral synthesis problems on locally compact groups},
Monatsh. Math. \textbf{161} (2010), 223--232.


\bibitem{Szekelyhidi2023}
L.~Sz\'ekelyhidi,
\emph{Spectral synthesis on varieties},
arXiv:2306.17438.

\bibitem{Szekelyhidi2024}
L.~Sz\'ekelyhidi,
\emph{New results on spectral synthesis},
Monatsh. Math. \textbf{205} (2024), 199--204.

\end{thebibliography}
\end{document}